\documentclass[10pt]{amsart}

\usepackage{amsmath,amssymb,amsthm,mathrsfs}
\usepackage{booktabs,array}
\usepackage[colorlinks=true,linkcolor=blue,citecolor=blue]{hyperref}
\newtheorem{theorem}{Theorem}[section]
\newtheorem{lemma}[theorem]{Lemma}
\newtheorem{proposition}[theorem]{Proposition}

\theoremstyle{definition}

\newtheorem{remark}[theorem]{Remark}

\theoremstyle{plain}

\newcommand{\R}{\mathbb{R}}
\newcommand{\C}{\mathbb{C}}
\newcommand{\Z}{\mathbb{Z}}
\newcommand{\Sspace}{\mathcal{S}}
\newcommand{\F}{\mathcal{F}}
\newcommand{\dd}{\,\mathrm{d}}

\numberwithin{equation}{section}

\newtheorem{conjecture}{Conjecture}
\newtheorem{problem}{Problem}

\title[Fourier-odd function vanishing on the integral-spin locus]{An explicit Fourier-odd Schwartz function on $\R^{2c}$\\ vanishing on the integral-spin locus}

\author{Malik Amir}

\address{société québécoise de l'intelligence artificielle en médecine, montreal, canada.}

\address{imaging and engineering axis, crchum,
montreal, canada.}

\address{faculty of medicine, université de montréal,
montreal, quebec, canada.}

\email{malik.amir.math@gmail.com}

\urladdr{\href{https://scholar.google.com/citations?user=uG67CWYAAAAJ}
{Google Scholar}}

\author{Andreas Hatziiliou}

\address{Independent Researcher, Montreal, Canada}

\email{math@hatz.dev}

\urladdr{\href{https://scholar.google.com/citations?user=p44C2FsAAAAJ&hl=en}
{Google Scholar}}

\hypersetup{
  pdftitle={An explicit Fourier-odd Schwartz function on R^{2c} vanishing on the integral-spin locus},
  pdfauthor={Malik Amir, Andreas Hatziiliou},
  pdfsubject={Fourier eigenfunctions, Gaussian chirps, Laguerre polynomials, modular bootstrap},
  pdfkeywords={Fourier eigenfunction, Gaussian chirp, Laguerre polynomials, Schwartz space, modular bootstrap, sphere packing, sign uncertainty}}


\date{}

\begin{document}

\begin{abstract}
For every integer $c\geq1$, we construct an explicit nonzero
real-valued Schwartz function on $\mathbb{R}^c\times\mathbb{R}^c$
with Fourier eigenvalue $-1$, invariant under $O(c)\times O(c)$
and interchange of the two factors, and vanishing identically
on the integral-spin locus
$\|x\|^2-\|y\|^2\in2\mathbb{Z}$. This construction disproves
a conjecture of Afkhami-Jeddi, Cohn, Hartman and Tajdini
concerning the spinning modular bootstrap for conformal field
theories with $U(1)^c\times U(1)^c$ symmetry. In particular,
replacing strict positivity at the origin by nonnegativity
admits a single nontrivial auxiliary function satisfying the
relaxed sign conditions simultaneously for every positive
spectral-gap threshold, while imposing no constraint on the
spectrum. The construction reduces to a polynomial fixed-point
equation arising from the Fourier transform of complex Gaussians
and expressed in terms of generalized Laguerre polynomials,
for which a cubic solution exists in every dimension.
\end{abstract}

\maketitle
\clearpage

\tableofcontents

\clearpage

\section{Introduction}\label{sec:intro}

Linear programming bounds reduce an extremal problem to the search
for an auxiliary function satisfying prescribed sign conditions
together with its Fourier transform. Sharpness of the resulting
bound requires that the auxiliary function vanish on the
configuration attaining it. Two seemingly distinct problems that
admit such a formulation, sphere packing in Euclidean space and
the modular bootstrap for two-dimensional conformal field theories
(CFTs), are in fact equivalent in a precise sense~\cite{hmr2019}.
In the context of the spinning modular bootstrap, Afkhami-Jeddi,
Cohn, Hartman and Tajdini conjectured that the strict positivity
condition $f(0,0)>0$ on the auxiliary function could be relaxed
to $f(0,0)\geq 0$ without affecting the resulting
bound~\cite{afkhamijeddi2021}. We disprove this conjecture by
constructing, in every dimension, an explicit Fourier eigenfunction
that satisfies the relaxed sign conditions yet imposes no
constraint on the spectrum.

\subsection{Linear programming bounds and magic functions}
\label{sec:lit-lp}

Drawing on the linear programming bounds for error-correcting codes,
Cohn and Elkies~\cite{cohn-elkies} developed an analogous method for
sphere packing. They showed that if $g\colon\R^d\to\R$ is an
admissible function satisfying $\widehat g\geq0$ everywhere,
$\widehat g(0)>0$, and $g(x)\leq0$ for $|x|\geq\rho$, then the
density of any sphere packing in $\R^d$ is bounded above by $\frac{g(0)}{\widehat g(0)}\operatorname{vol}(B^d_{\rho/2})$.
At the time, this method yielded the best known upper bounds in
at least dimensions $4$ through $36$, leading Cohn and Elkies to
conjecture that it would yield sharp bounds in dimensions $8$
and $24$~\cite{cohn-elkies}. An alternative proof of their main
theorem, based on theta series, was given by Cohn~\cite{cohn2002}.
Cohn and Zhao~\cite{cohn-zhao} subsequently showed that the
Cohn--Elkies bound is at least as strong as the
Kabatiansky--Levenshtein bound in every dimension. A significant step towards resolving the conjecture in dimension
$24$ came with the work of Cohn and Kumar~\cite{cohn-kumar},
who combined analytic arguments with computer-assisted verification
of explicit polynomial inequalities to establish the uniqueness
of the Leech lattice as the densest lattice in $\R^{24}$. Moreover,
they showed that the density of any sphere packing in $\R^{24}$
exceeds that of the Leech lattice by a factor of at most
$1+1.65\cdot10^{-30}$.

The conjecture was ultimately settled in dimension~$8$ by
Viazovska~\cite{viazovska8} and, shortly thereafter, in
dimension~$24$ by Cohn, Kumar, Miller, Radchenko and
Viazovska~\cite{ckmrv24}, who also established the uniqueness of
the Leech lattice among optimal periodic packings. At the heart
of both proofs lies the construction of an optimal auxiliary
function, commonly referred to as the ``magic function'', from
Fourier eigenfunctions with prescribed zeros obtained as Laplace
transforms of modular and quasimodular forms~\cite{fgh2021}.
For expository accounts, see~\cite{cohn-notices,delaat-vallentin,viazovska-icm},
and for background on modular forms, see~\cite{zagier}.
A remarkable feature of these functions is that their positive
zeros coincide precisely with the lengths $\sqrt{2n}$ of nonzero
lattice vectors, with $n\geq1$ for $E_8$ and $n\geq2$ for the
Leech lattice~\cite{zubrilina}. The distribution of zeros in
other dimensions was investigated by Zubrilina~\cite{zubrilina},
while Cohn and Miller~\cite{cohn-miller} studied sequences of
functions associated with the optimal bounds in dimensions $8$
and $24$, formulating conjectures on the positivity and growth
of their limits. The modular inequalities underlying Viazovska's
proof were subsequently established without recourse to computer
calculations by Romik~\cite{romik}, and algebraic proofs of the
corresponding inequalities in both dimensions were given by
Lee~\cite{lee2024}. Feigenbaum, Grabner and Hardin~\cite{fgh2021}
provided a unified treatment of these constructions, extending
them to all dimensions divisible by four. In dimension~$4$,
Lautzenheiser~\cite{lautzenheiser} exhibited a weakly holomorphic
modular form yielding a Fourier eigenfunction of potential
relevance to the optimality of the $D_4$ lattice. Beyond sphere
packing, the development of Fourier interpolation formulas has
led to sharp linear programming bounds for energy, establishing
the universal optimality of $E_8$ and the Leech
lattice~\cite{ckmrv-univ}.

The sharpness of the Cohn--Elkies bound in dimensions $8$ and
$24$ is conjectured to be exceptional among dimensions
$d>2$~\cite{li-dual}. Substantial evidence in support of this
conjecture has emerged from the study of the dual linear
programming problem. Using modular forms to construct dual
feasible points, Cohn and Triantafillou~\cite{cohn-triantafillou}
established a substantial gap between the Cohn--Elkies bound
and the best known packing densities in dimensions $12$, $16$,
$20$, $28$ and $32$. By extending this approach to modular forms
of odd weight and nontrivial character, de Courcy-Ireland, Dostert
and Viazovska~\cite{dcdv} proved that the bound is not sharp in
dimension~$6$. Through discrete reductions, Li~\cite{li-dual}
obtained analogous separation results in all dimensions
$3\leq d\leq13$ with the exception of $d=8$. Further improvements
on the linear programming bound have been obtained through
semidefinite programming, notably by incorporating three-point
constraints in dimensions $4$ through $7$ and $9$ through
$16$~\cite{cdls}. Related techniques have also been applied to
packings of spheres of varying radii~\cite{dov}.

\subsection{The modular bootstrap and sphere packing}
\label{sec:lit-boot}

In two-dimensional CFTs, modular invariance of the torus partition
function imposes strong constraints on the spectrum of
operators~\cite{cardy}. A central idea of the modern conformal
bootstrap is to derive bounds on spectral data by applying linear
functionals to such consistency conditions, an approach originally
developed in the context of crossing symmetry in four-dimensional
CFTs~\cite{rrtv}. Exploiting modular invariance, Hellerman~\cite{hellerman}
proved that every unitary CFT with $c,\tilde c>1$ and no extended
chiral algebra admits a primary operator of dimension
$0<\Delta_1<\frac{c+\tilde c}{12}+0.473695$. This bound was
subsequently improved by Friedan and Keller~\cite{friedan-keller}
using the linear functional method. Further numerical investigations
by Collier, Lin and Yin~\cite{cly} yielded bounds through semidefinite
programming, some of which are saturated by known CFTs. Related
developments include the study of theories with holomorphic and
antiholomorphic currents~\cite{bls}, the universality of the spectrum
at large central charge~\cite{hks}, and the development of efficient
algorithms based on truncations of the crossing equations to finite
systems of polynomial equations~\cite{aht}. At high energies, the
problem of determining optimal bounds on the number of operators
in a given interval of scaling dimensions reduces to the classical
Beurling--Selberg extremal problem~\cite{mukhametzhanov-pal}.

The connection with sphere packing was made precise by Hartman,
Maz\'a\v{c} and Rastelli~\cite{hmr2019}, who established the
equivalence between the modular bootstrap bound for theories with
chiral algebra $U(1)^c$ and the Cohn--Elkies bound in dimension
$d=2c$. By adapting the analytic functionals originally developed
for the conformal bootstrap of correlation
functions~\cite{mazac2016,mazac-paulos}, they recovered, for $c=4$
and $c=12$, the magic functions underlying the solutions to the
sphere packing problem in dimensions $8$ and
$24$~\cite{viazovska8,ckmrv24}. Building on this correspondence,
Afkhami-Jeddi, Cohn, Hartman, de Laat and Tajdini~\cite{acdlht}
undertook a numerical study of the spinless modular bootstrap for
$U(1)^c\times U(1)^c$, in which only scaling dimensions enter the
constraints. Their computations provide numerical evidence against
sharpness for all $c<90$, apart from the known cases $c=1/2$, $4$
and $12$, and the conjectured case $c=1$. The limitations of the
polynomial-times-Gaussian functions underlying these computations
were investigated by Cohn, Dong and Gon\c{c}alves~\cite{cdg}, who
showed that allowing the polynomial degree to grow sublinearly in
the dimension yields no asymptotic improvement over polynomials of
degree at most three, both for sphere packing bounds and for the
spinless modular bootstrap of free bosons.

The spinning modular bootstrap incorporates the spin of each state
alongside its scaling dimension. In this setting, Afkhami-Jeddi,
Cohn, Hartman and Tajdini~\cite{afkhamijeddi2021} studied free
bosonic CFTs with $U(1)^c\times U(1)^c$ symmetry, parametrized by
the Narain moduli space. Averaging the partition function over this
space yields a sum over three-dimensional topologies, a phenomenon
also investigated by Maloney and Witten~\cite{maloney-witten}.
The harmonic analysis of such partition functions was subsequently
developed in~\cite{bcfmp}. For small values of $c$, Afkhami-Jeddi
et al.~\cite{afkhamijeddi2021} obtained bounds on the spectral gap,
constructed Narain lattices with large gaps and derived an analytic
functional for a single self-dual boson. An intriguing connection
with coding theory arises from the observation that, for Narain
theories constructed from quantum codes, modular invariance reduces
to a handful of algebraic identities~\cite{dymarsky-shapere}.
Indeed, every known optimal Narain theory admits such a
construction~\cite{acd}. Further improvements to numerical bounds
can be obtained by imposing integrality of the spectral
degeneracies. At $c=3$, under a mild additional assumption, this
constraint brings the upper bound on the spectral gap down to the
value attained at the $\mathrm{SU}(4)_1$ point of the Narain moduli
space~\cite{fitzpatrick-li}. A particularly striking improvement
was recently obtained for Virasoro theories with
$c-1=3\cdot10^{-3}$, where the rigorous bound decreases from
$\Delta_{\mathrm{gap}}\lesssim0.5$ to
$\Delta_{\mathrm{gap}}<0.041$~\cite{blft}. Other recent approaches
exploit the total positivity of Hankel matrices to derive bounds
independent of spin truncation~\cite{chhlrw}, or formulate the
search for consistent spectra as a loss minimization
problem~\cite{bflt}. The scope of bootstrap methods extends beyond
conformal field theory to bounds on Laplace eigenvalues of closed
hyperbolic manifolds~\cite{bonifacio}. For hyperbolic orbifolds,
some of these bounds agree with the eigenvalues of explicit
examples to eleven significant digits, although Radcliffe~\cite{radcliffe}
showed that, under reasonable assumptions on numerical convergence,
they are not saturated. Bootstrap techniques have also found
applications to Euclidean lattices~\cite{bertucci-bonifacio}.

\subsection{Sign uncertainty and nondegeneracy}
\label{sec:lit-sign}
A closely related class of extremal problems in Fourier analysis
admits a weaker normalization at the origin. The sign uncertainty
principle of Bourgain, Clozel and Kahane~\cite{bck} asserts that a
nonzero real-valued function $g$ and its real-valued Fourier
transform $\widehat g$, both nonpositive at the origin, cannot
simultaneously be nonnegative outside arbitrarily small
neighbourhoods of the origin~\cite{gor-regularity}. Using modular
forms, Cohn and Gon\c{c}alves~\cite{cohn-goncalves} determined the
sharp constant in dimension~$12$. More precisely, if $g(0)\leq0$,
$\widehat g(0)\leq0$, $g(x)\geq0$ for $|x|\geq r_1$ and
$\widehat g(\xi)\geq0$ for $|\xi|\geq r_2$, then $r_1r_2\geq2$,
with equality attainable. In dimension~$1$, every sufficiently
regular Fourier-invariant function vanishing at the origin admits
a root in $(\kappa,\infty)$, where the optimal constant satisfies
$0.45\leq\kappa\leq0.594$. Extremizers are known to exist and to
possess infinitely many double roots~\cite{goss}. Analogues of the
sign uncertainty principle have since been established for Fourier
and Dini series, the Hilbert, discrete Fourier and Hankel
transforms, spherical harmonics and Jacobi polynomials~\cite{gor-new}.
Further developments concern the behaviour of minimizing sequences
and concentration of mass~\cite{gor-regularity}, sign patterns
resonating with a prescribed function~\cite{cqh}, and the study of
bandlimited functions through de Branges spaces~\cite{cir}. In
high dimensions, asymptotic sharpness has been established within
the class of polynomial-times-Gaussian functions of sublinear
degree~\cite{cdg}, while Edwin~\cite{edwin} obtained an improved
lower bound for the sign uncertainty constant. More recently,
quasimodular forms have yielded the upper bound
$\mathrm{A}_+(d)\leq\sqrt{2\lfloor d/16\rfloor+2}$ for every
dimension divisible by four~\cite{lee2026}.

The relevance of sign uncertainty to the present problem lies
in the fact that nonstrict inequalities at the origin, together
with the sole nondegeneracy condition $g\not\equiv0$, suffice to
yield a nontrivial bound. A crucial distinction, however, lies
in the geometry of the sets on which the sign conditions are
imposed. In sign uncertainty problems, these sets have positive
Lebesgue measure, typically comprising the complement of a ball,
and the identities $\int g=\widehat g(0)$ and
$\int\widehat g=g(0)$ relate the values at the origin to the
global sign distribution of the two functions. In the spinning
modular bootstrap, by contrast, nonnegativity is required only
on a countable union of hypersurfaces of Lebesgue measure zero.
A function may therefore be nonzero on $\R^{2c}$ while vanishing
identically on the entire locus where the sign conditions are
imposed. It is precisely this possibility that underlies our
counterexample, as we explain in Section~\ref{sec:problem}.

\subsection{Fourier interpolation and uniqueness}
\label{sec:lit-interp}

The construction of the magic functions has also given rise to a
rich theory of Fourier interpolation~\cite{cohn-bams}. In a seminal
work, Radchenko and Viazovska~\cite{rv} obtained an explicit
interpolation formula recovering a Schwartz function on $\R$ from
the values of the function and its Fourier transform on
$\{0,\pm\sqrt1,\pm\sqrt2,\dots\}$, with an interpolating basis
constructed from weakly holomorphic modular forms for the theta
group. Stoller~\cite{stoller} extended this result to all dimensions
$d\geq2$, showing that a Schwartz function on $\R^d$ is uniquely
determined by its restrictions and those of its Fourier transform
to the spheres of radius $\sqrt n$ centred at the origin. The
stability of this uniqueness property under perturbations of the
sampling spheres was subsequently established by Ramos and
Stoller~\cite{ramos-stoller}, who also derived corresponding
Heisenberg uniqueness results for the hyperbola. In this setting,
Hedenmalm and Montes-Rodr\'{\i}guez~\cite{hmr-hup} characterized
the lattice crosses forming a Heisenberg uniqueness pair with the
hyperbola $x_1x_2=1$, a problem later extended to perturbed
lattice crosses by Giri and Rawat~\cite{giri-rawat}. A different
approach to Fourier uniqueness in even dimensions, drawing on the
uniqueness theory of the Klein--Gordon equation, was developed by
Bakan, Hedenmalm, Montes-Rodr\'{\i}guez, Radchenko and
Viazovska~\cite{bhmrv}. For further results on uniqueness and
non-uniqueness pairs, see~\cite{kns}. From this perspective, the
integral-spin condition leads naturally to a Fourier uniqueness
problem in which the sampling spheres are replaced by level sets
of the indefinite quadratic form $\|x\|^2-\|y\|^2$, consisting of
hyperboloids and the null cone. The implications of
Theorem~\ref{thm:main} for this problem are discussed in
Remark~\ref{rem:uniqueness}.

\subsection{Main techniques}
\label{sec:techniques}

The results surveyed above draw on several complementary
techniques, which we briefly recall to place our construction
in context.

\emph{Duality and certificates.} The linear programming approach
rests on the observation that a single auxiliary function suffices
to certify a bound. The dual problem provides insight into the
configurations or spectra that saturate the bound, on which
sharpness forces the auxiliary function to
vanish~\cite{cohn-elkies,hmr2019,cohn-triantafillou,li-dual}.

\emph{Numerical optimization.} In practice, one restricts the
search to auxiliary functions of the form of a polynomial times
a Gaussian, or to linear functionals involving finitely many
derivatives. The resulting finite-dimensional problems lend
themselves to linear or semidefinite
programming~\cite{cohn-elkies,cly,acdlht,afkhamijeddi2021,cdls}.
Further refinements include the imposition of integrality
constraints~\cite{fitzpatrick-li,blft} and formulations in terms
of Hankel matrices that yield bounds independent of spin
truncation~\cite{chhlrw}.

\emph{Modular forms.} A particularly fruitful approach to the
construction of extremal Fourier eigenfunctions with prescribed
zeros consists in taking Laplace transforms of modular and
quasimodular forms~\cite{viazovska8,ckmrv24,fgh2021,cohn-goncalves,lee2026}.
The same machinery underlies the construction of Fourier
interpolation bases~\cite{rv,ckmrv-univ}.

\emph{Analytic functionals.} In certain instances of the conformal
bootstrap, extremal functionals admit explicit analytic
expressions~\cite{mazac2016,mazac-paulos}. Their adaptation to
the modular bootstrap has led to the recovery of the magic
functions in dimensions $8$ and $24$~\cite{hmr2019}, as well as
the construction of an extremal functional for the self-dual
boson~\cite{afkhamijeddi2021}.

\emph{Hermite and Laguerre expansions.} A classical approach to
the study of Fourier eigenfunctions exploits the spectral
decomposition of the Fourier transform in the Hermite basis,
which in the radial setting reduces to an expansion in generalized
Laguerre polynomials multiplied by a
Gaussian~\cite{goss,cdg,szego,thangavelu,dlmf}.

Our construction is closest in spirit to this last approach,
with one essential modification. In place of the usual real
Gaussian, we consider a complex Gaussian of the form
$e^{-\pi(Ar+Bs)}$, with $AB=1$, chosen so that the Fourier
transform simply interchanges $A$ and $B$. Multiplying this
Gaussian by an antisymmetric polynomial reduces the construction
of a Fourier-odd function to a polynomial fixed-point problem.
The resulting operator, expressed in terms of generalized Laguerre
polynomials, is upper triangular in the monomial basis, with
diagonal entries $e^{2\pi ij/3}$ independent of the dimension.
Taking the imaginary part of the resulting polynomial times
Gaussian yields the desired Fourier eigenfunction. The entire
construction is elementary, uniform in the dimension, and requires
neither numerical optimization nor the machinery of modular
forms or analytic functionals.

\subsection{The problem: a conjecture of Afkhami-Jeddi, Cohn,
Hartman and Tajdini}
\label{sec:problem}

The spinning modular bootstrap for two-dimensional conformal field
theories with $U(1)^c\times U(1)^c$ symmetry admits a formulation
in terms of Fourier eigenfunctions on $\R^{2c}=\R^c\times\R^c$.
For $x,y\in\R^c$, we introduce the notation
\begin{equation}\label{eq:rs}
r=\|x\|^2,\qquad s=\|y\|^2,\qquad
\Delta=\frac{r+s}{2},\qquad
\ell=\frac{r-s}{2},
\end{equation}
where $\Delta$ and $\ell$ correspond to the scaling dimension and
spin, respectively. Throughout this paper, we adopt the Fourier
transform convention
\begin{equation}\label{eq:FT}
\widehat f(\xi,\eta)
=\int_{\R^{2c}}f(x,y)
e^{-2\pi i(x\cdot\xi+y\cdot\eta)}\dd x\dd y.
\end{equation}

As established in~\cite[\S3.2]{afkhamijeddi2021}, an upper bound
$\Delta_1<\Delta_{\mathrm{gap}}$ on the spectral gap follows from
the existence of a real-valued Schwartz function $f$ satisfying
$\widehat f=-f$, $f(0,0)>0$, and
\begin{equation}\label{eq:positivity}
f(x,y)\geq 0
\qquad\text{whenever}\qquad
\ell\in\Z,\quad
\Delta\geq\Delta_{\mathrm{gap}}.
\end{equation}
By averaging over the relevant symmetry groups, one may further
assume, without loss of generality, that $f$ is invariant under
the action of $O(c)\times O(c)$ and under interchange of the two
factors. Table~\ref{tab:criteria} places this criterion alongside
the Cohn--Elkies bound and the sign uncertainty principle,
highlighting the different roles played by the conditions at
the origin.

\begin{table}[ht]
\centering
\footnotesize
\renewcommand{\arraystretch}{1.25}
\setlength{\tabcolsep}{3pt}
\begin{tabular}{@{}>{\raggedright\arraybackslash}p{0.19\linewidth}
>{\raggedright\arraybackslash}p{0.31\linewidth}
>{\raggedright\arraybackslash}p{0.19\linewidth}
>{\raggedright\arraybackslash}p{0.22\linewidth}@{}}
\toprule
Criterion & Sign conditions & Normalization & Conclusion\\
\midrule
Cohn--Elkies bound~\cite{cohn-elkies}
 & $g\leq0$ for $|x|\geq\rho$,\newline $\widehat g\geq0$ on $\R^d$,
 & $\widehat g(0)>0$,
 & Packing density at most
 $\frac{g(0)}{\widehat g(0)}\operatorname{vol}(B^d_{\rho/2})$.\\
\addlinespace
Sign uncertainty~\cite{bck,cohn-goncalves}
 & $g\geq0$ for $|x|\geq r_1$,\newline
 $\widehat g\geq0$ for $|\xi|\geq r_2$,
 & $g(0)\leq0$,\newline $\widehat g(0)\leq0$,\newline $g\not\equiv0$,
 & $r_1r_2$ bounded away from zero,\newline
 $r_1r_2\geq2$ if $d=12$.\\
\addlinespace
Spinning bootstrap~\cite{afkhamijeddi2021}
 & $\widehat f=-f$,\newline $f\geq0$ whenever\newline
 $\ell\in\Z$ and $\Delta\geq\Delta_{\mathrm{gap}}$,
 & $f(0,0)>0$,
 & $\Delta_1<\Delta_{\mathrm{gap}}$.\\
\addlinespace
Relaxation\newline (Conjecture~\ref{conj:nonneg})
 & Same as for the spinning bootstrap,
 & $f(0,0)\geq0$,\newline $f\not\equiv0,$
 & $\Delta_1\leq\Delta_{\mathrm{gap}}$ conjectured,\newline
 disproved by Theorem~\ref{thm:refute}.\\
\bottomrule
\end{tabular}
\caption{Comparison of the sign and normalization conditions
underlying three linear programming criteria and the proposed
relaxation of the spinning modular bootstrap.}
\label{tab:criteria}
\end{table}

A difficulty with the strict positivity requirement at the origin
is that it precludes the direct certification of a sharp bound,
since an extremal auxiliary function is expected to satisfy
$f(0,0)=0$. This difficulty is already apparent in the case $c=1$,
where Afkhami-Jeddi et al.~\cite[\S3.2]{afkhamijeddi2021}
first construct a function satisfying $f(0,0)=0$ at the optimal
threshold $\Delta_{\mathrm{gap}}=1/2$, and subsequently approximate
it by functions satisfying the strict positivity requirement.
Motivated by this observation, they proposed the following
relaxation.
\begin{quote}
``The optimal choice of $f$ will have $f(0,0)=0$. We conjecture that
replacing the condition $f(0,0)>0$ with $f(0,0)\geq0$ is enough to
obtain $\Delta_1\leq\Delta_{\mathrm{gap}}$ as long as $f$ is not
identically zero, but we do not know how to prove
it.''~\cite[\S3.2]{afkhamijeddi2021}
\end{quote}
In the notation introduced above, the conjecture takes the
following form.

\begin{conjecture}[{Afkhami-Jeddi, Cohn, Hartman and
Tajdini~\cite[\S3.2]{afkhamijeddi2021}}]
\label{conj:nonneg}
Let $c\geq1$ be an integer and $\Delta_{\mathrm{gap}}>0$.
Suppose there exists a nonzero real-valued Schwartz function
$f$ on $\R^{2c}$ satisfying $\widehat f=-f$, $f(0,0)\geq0$
and~\eqref{eq:positivity}. Then every compact unitary CFT with
$U(1)^c\times U(1)^c$ current algebra satisfies
$\Delta_1\leq\Delta_{\mathrm{gap}}$.
\end{conjecture}

To appreciate the subtlety of this relaxation, it is instructive
to recall where strict positivity enters the standard argument.
Applying the linear functional associated with $f$ to the modular
crossing equation yields a vanishing sum in which the vacuum
contributes $f(0,0)$ and each nonvacuum primary of dimension
at least $\Delta_{\mathrm{gap}}$ contributes a nonnegative
quantity. In the absence of a nonvacuum primary below the
prescribed threshold, strict positivity of the vacuum
contribution therefore yields an immediate contradiction
(see Section~\ref{sec:cft}). When $f(0,0)=0$, however, the
argument requires at least one nonvacuum contribution to be
strictly positive. The question underlying
Conjecture~\ref{conj:nonneg} is whether the global nondegeneracy
condition $f\not\equiv0$ suffices to rule out the simultaneous
vanishing of all these contributions. This motivates the
following existence problem.

\begin{problem}\label{prob:existence}
Given an integer $c\geq1$ and a threshold
$\Delta_{\mathrm{gap}}>0$, does there exist a nonzero real-valued
function $f\in\Sspace(\R^{2c})$ satisfying
\begin{equation}\label{eq:problem}
\begin{aligned}
\widehat f&=-f,\\
f(Ux,Vy)&=f(x,y)
&&\text{for all }U,V\in O(c),\\
f(x,y)&=f(y,x),\\
f(x,y)&\geq 0
&&\text{whenever }\ell\in\Z,\quad
\Delta\geq\Delta_{\mathrm{gap}},\\
f(0,0)&=0?
\end{aligned}
\end{equation}
\end{problem}

The key observation is that the sign condition~\eqref{eq:positivity}
is imposed exclusively on the \emph{integral-spin locus}
\[
\Sigma_c=\{(x,y)\in\R^c\times\R^c:\ \|x\|^2-\|y\|^2\in2\Z\},
\]
a countable union of quadric hypersurfaces in $\R^{2c}$.
Consequently, a nonzero Fourier eigenfunction satisfying the
prescribed symmetries and vanishing identically on $\Sigma_c$
would solve Problem~\ref{prob:existence} simultaneously for
every $\Delta_{\mathrm{gap}}>0$, rendering the proposed
relaxation vacuous. It is precisely such a function that we
construct in this paper.

\subsection{Main result}

Our main result provides an explicit solution to
Problem~\ref{prob:existence} in every dimension.

\begin{theorem}\label{thm:main}
For every integer $c\geq1$, there exists a nonzero real-valued
Schwartz function $f$ on $\R^{2c}$ satisfying
\[
\widehat f=-f,\qquad f(0,0)=0,
\]
invariant under the action of $O(c)\times O(c)$ and interchange
of the two factors, and vanishing identically on the integral-spin
locus $\Sigma_c$.

More precisely, such a function is given by
\begin{equation}\label{eq:candidate}
f(x,y)=
\sin\left(\frac{\pi}{2}(r-s)\right)
\bigl(Q_c(s)-Q_c(r)\bigr)
e^{-\frac{\pi\sqrt{3}}{2}(r+s)},
\end{equation}
where
\begin{equation}\label{eq:Qc}
Q_c(t)=t^3
-\frac{(c+4)\sqrt{3}}{2\pi}t^2
+\frac{(c+2)(c+4)}{4\pi^2}t.
\end{equation}
In particular, $f$ satisfies~\eqref{eq:positivity} simultaneously
for all $\Delta_{\mathrm{gap}}>0$.
\end{theorem}

The significance of Theorem~\ref{thm:main} lies in the fact that
a single nontrivial Fourier eigenfunction satisfies the relaxed
bootstrap conditions for arbitrarily small spectral-gap thresholds,
while its vanishing on the entire integral-spin locus renders
every contribution to the modular crossing equation identically
zero. To see how this contradicts Conjecture~\ref{conj:nonneg},
consider the product of $c$ self-dual compact bosons, whose
spectral gap is $\Delta_1=1/2$. The conjecture would then imply
$\Delta_1\leq\Delta_{\mathrm{gap}}$ for every
$\Delta_{\mathrm{gap}}>0$, contradicting the known gap whenever
$0<\Delta_{\mathrm{gap}}<1/2$. This argument, formalized in
Theorem~\ref{thm:refute} of Section~\ref{sec:conjecture}, applies
uniformly to all $c\geq1$. For $c=2$, the $\mathrm{SU}(3)_1$
theory, whose spectral gap is $\Delta_1=2/3$, extends the range
of counterexamples to $0<\Delta_{\mathrm{gap}}<2/3$. Thus,
nonnegativity at the origin together with the global condition
$f\not\equiv0$ is insufficient to recover the spectral-gap bound.

\begin{remark}\label{rem:uniqueness}
Theorem~\ref{thm:main} also admits an interpretation in the
language of Fourier uniqueness. Since $\widehat f=-f$, the
function $f$ and its Fourier transform vanish simultaneously
on $\Sigma_c$. Consequently, the level sets of the indefinite
quadratic form $\|x\|^2-\|y\|^2$ corresponding to even integers
do not constitute a Fourier uniqueness set for
$\Sspace(\R^{2c})$. This stands in contrast to the uniqueness
theorem of Stoller~\cite{stoller}, extending the one-dimensional
result of Radchenko and Viazovska~\cite{rv}, according to which
a Schwartz function and its Fourier transform are uniquely
determined by their restrictions to the origin-centred spheres
of radii $\sqrt n$, $n\geq0$.
\end{remark}

\subsection{Strategy and organization}

The starting point of our construction is the elementary
observation that the factor
\[
\sin\left(\frac{\pi}{2}(r-s)\right),
\]
vanishes precisely on the integral-spin locus. The principal
difficulty is to reconcile this prescribed vanishing with the
Fourier eigenfunction condition. To this end, we realize the
sine factor as the oscillatory part of a complex Gaussian
\[
e^{-\pi(Ar+Bs)},\qquad
A=\frac{\sqrt{3}}{2}-\frac{i}{2},
\qquad B=\overline A=A^{-1}.
\]
The choice $AB=1$ ensures that the Fourier transform simply
interchanges $A$ and $B$, with the multiplicative constants
cancelling in every dimension.

We then seek an antisymmetric polynomial factor of the form
$Q(s)-Q(r)$ for which the Fourier transform of the resulting
complex function coincides with its complex conjugate. Taking
the imaginary part yields a Fourier-odd function with the
desired symmetries and vanishing properties. The determination
of $Q$ thus reduces to a polynomial fixed-point equation
involving generalized Laguerre polynomials. A notable feature
of the associated operator is that, although its coefficients
depend on $c$, its diagonal entries are independent of the
dimension. This ultimately allows us to obtain a cubic solution
for every $c\geq1$.

The remainder of the paper is organized as follows.
Section~\ref{sec:prelim} develops the Fourier transform identities
for Gaussian moments and derives the associated polynomial
fixed-point equation. In Section~\ref{sec:proof}, we prove
Theorem~\ref{thm:main}, extend the construction to a broader
family of solutions and establish the rigidity of the Gaussian
parameters. Section~\ref{sec:cft} recalls the spinning modular
bootstrap and its Fourier-analytic formulation. Finally, in
Section~\ref{sec:conjecture}, we establish
Theorem~\ref{thm:refute}, thereby disproving
Conjecture~\ref{conj:nonneg}, and clarify the role of strict
positivity in the bootstrap argument.

\section{Gaussian moments and the fixed-point system}
\label{sec:prelim}

\subsection{Gaussian Fourier transforms}
\label{sec:moments}

We begin by deriving an explicit expression for the Fourier
transform of Gaussian moments in terms of generalized Laguerre
polynomials. For $g\in L^1(\R^c)$, we write
\begin{equation}\label{eq:Fc}
\F_c g(\xi)
=\int_{\R^c}g(u)e^{-2\pi i u\cdot\xi}\dd u,
\end{equation}
so that $\F=\F_c\otimes\F_c$ on $\R^{2c}=\R^c\times\R^c$.

Recall that the generalized Laguerre polynomials are given by
\begin{equation}\label{eq:laggen}
L_j^{(\alpha)}(t)
=\sum_{k=0}^{j}
(-1)^k\binom{j+\alpha}{j-k}\frac{t^k}{k!}.
\end{equation}
Of particular relevance to our construction are the classical
recurrence relations~\cite{dlmf,szego}
\begin{equation}\label{eq:lagrecalpha}
\begin{aligned}
t(L_j^{(\alpha)})'(t)
&=jL_j^{(\alpha)}(t)
-(j+\alpha)L_{j-1}^{(\alpha)}(t),\\
(j+1)L_{j+1}^{(\alpha)}(t)
&=(2j+\alpha+1-t)L_j^{(\alpha)}(t)
-(j+\alpha)L_{j-1}^{(\alpha)}(t),
\end{aligned}
\end{equation}
with the convention $L_{-1}^{(\alpha)}=0$. Throughout this
section, we set
\begin{equation}\label{eq:alphac}
\alpha=\frac{c}{2}-1.
\end{equation}

\begin{lemma}\label{lem:momentsc}
Let $\lambda\in\C$ with $\operatorname{Re}\lambda>0$ and let
$j$ be a nonnegative integer. For $\eta\in\R^c$, writing
$\sigma=\|\eta\|^2$, we have
\begin{equation}\label{eq:momentsc}
\begin{aligned}
&\int_{\R^c}
\|u\|^{2j}e^{-\pi\lambda\|u\|^2}
e^{-2\pi i u\cdot\eta}\dd u\\
&\qquad =
j!\,\pi^{-j}\lambda^{-c/2-j}
L_j^{(\alpha)}
\left(\frac{\pi\sigma}{\lambda}\right)
e^{-\pi\sigma/\lambda}.
\end{aligned}
\end{equation}
\end{lemma}

\begin{proof}
The case $j=0$ follows from the classical Fourier transform
of the Gaussian~\cite[Ch.~6]{stein}, extended by analytic
continuation from the positive real axis to the right half-plane,
\begin{equation}\label{eq:gauss0c}
\F_c\left[e^{-\pi\lambda\|\cdot\|^2}\right](\eta)
=\lambda^{-c/2}e^{-\pi\sigma/\lambda}.
\end{equation}
Here and throughout, complex powers are defined using the
principal branch of the logarithm on the right half-plane.

The higher-order moments are obtained by successive
differentiation with respect to the Gaussian parameter.
Indeed, since
\[
\|u\|^{2j}e^{-\pi\lambda\|u\|^2}
=(-\pi^{-1}\partial_\lambda)^j
e^{-\pi\lambda\|u\|^2},
\]
differentiating~\eqref{eq:gauss0c} under the integral sign gives
\begin{equation}\label{eq:psijc}
\begin{aligned}
&\int_{\R^c}
\|u\|^{2j}e^{-\pi\lambda\|u\|^2}
e^{-2\pi i u\cdot\eta}\dd u\\
&\qquad =
(-\pi^{-1}\partial_\lambda)^j
\left[\lambda^{-c/2}
e^{-\pi\sigma/\lambda}\right].
\end{aligned}
\end{equation}
The interchange of differentiation and integration is justified
by dominated convergence, uniformly on compact subsets of the
right half-plane.

To identify the resulting derivatives with generalized Laguerre
polynomials, set
\[
t=\frac{\pi\sigma}{\lambda},
\qquad
F_j(\lambda)
=j!\,\pi^{-j}\lambda^{-c/2-j}
L_j^{(\alpha)}(t)e^{-t}.
\]
Observing that $\partial_\lambda t=-t/\lambda$, a direct
calculation yields
\[
\begin{aligned}
-\pi^{-1}\partial_\lambda F_j
={}&j!\,\pi^{-j-1}
\lambda^{-c/2-j-1}e^{-t}\\
&\times\left[
(j+\alpha+1-t)L_j^{(\alpha)}(t)
+t(L_j^{(\alpha)})'(t)
\right].
\end{aligned}
\]
By the recurrence relations~\eqref{eq:lagrecalpha}, the
expression in brackets simplifies to
$(j+1)L_{j+1}^{(\alpha)}(t)$, whence
\[
-\pi^{-1}\partial_\lambda F_j=F_{j+1}.
\]
Together with the initial identity~\eqref{eq:gauss0c}, this
establishes~\eqref{eq:momentsc} by induction.
\end{proof}

Identities of this kind are classical in Fourier analysis
(see, for instance,~\cite{thangavelu}). While the cubic
construction of Theorem~\ref{thm:main} requires only the first
four cases $0\leq j\leq3$, the full generality of
Lemma~\ref{lem:momentsc} will be needed to establish the
family of solutions in Theorem~\ref{thm:family}.

\subsection{The polynomial operator}
\label{sec:opc}

We now specialize the Gaussian parameters to
\begin{equation}\label{eq:A}
A=e^{-i\pi/6}
=\frac{\sqrt3-i}{2},
\qquad
B=\overline A=A^{-1}
=\frac{\sqrt3+i}{2}.
\end{equation}
We shall make frequent use of the identities
\begin{equation}\label{eq:AB}
AB=1,\qquad
B-A=i,\qquad
A^3=-i,\qquad B^3=i.
\end{equation}

To isolate the action of the Fourier transform on the polynomial
factor of a Gaussian, we associate to each polynomial
$Q(t)=\sum_{j=0}^d a_jt^j$ the polynomial
\begin{equation}\label{eq:opc}
(\mathcal S_cQ)(t)
=\sum_{j=0}^d
a_j\,j!\,\pi^{-j}B^{-j}
L_j^{(\alpha)}(\pi At).
\end{equation}
This defines a $\C$-linear operator on $\C[t]$ preserving each
finite-dimensional subspace of polynomials of degree at most $d$.
Indeed, applying Lemma~\ref{lem:momentsc} term by term gives
\begin{equation}\label{eq:opcmeaning}
\begin{aligned}
&\F_c\left[
Q(\|\cdot\|^2)e^{-\pi B\|\cdot\|^2}
\right](\eta)\\
&\qquad =
B^{-c/2}e^{-\pi A\|\eta\|^2}
(\mathcal S_cQ)(\|\eta\|^2).
\end{aligned}
\end{equation}
Thus, once the Gaussian factor is extracted, the Fourier
transform acts on the remaining polynomial through the
finite-dimensional operator $\mathcal S_c$. The following
observation explains the distinguished role of cubic polynomials
in our construction.

\begin{lemma}\label{lem:opc}
With respect to the monomial basis ordered by increasing degree,
$\mathcal S_c$ is upper triangular, with diagonal entries
\begin{equation}\label{eq:opcdiag}
(-1)^jB^{-j}A^j=e^{2\pi i j/3},
\qquad j\geq0,
\end{equation}
independent of $c$. In particular, every nonzero polynomial
fixed by $\mathcal S_c$ has degree divisible by $3$.
\end{lemma}

\begin{proof}
Since the leading coefficient of $L_j^{(\alpha)}(t)$ is
$(-1)^j/j!$, it follows immediately from~\eqref{eq:opc} that
$\mathcal S_ct^j$ has degree $j$ and leading coefficient
\[
(-1)^jB^{-j}A^j
=(-A^2)^j=e^{2\pi i j/3}.
\]
This establishes both the upper triangularity of $\mathcal S_c$
and the asserted form of its diagonal entries.

Now suppose that $\mathcal S_cQ=Q$ for some nonzero polynomial
$Q$ of degree $d$. Comparing leading coefficients yields
\[
e^{2\pi i d/3}=1,
\]
whence $3\mid d$.
\end{proof}

The first positive degree at which a fixed point can occur is
therefore $3$, independently of the dimension. In
Section~\ref{sec:proof}, we show that this degree is attained
for every $c\geq1$ and determine the coefficients of the
corresponding cubic explicitly.

\subsection{The self-dual Gaussian}
\label{sec:chirp}

The particular choice of Gaussian parameters in~\eqref{eq:A}
is motivated by a simple symmetry of the Fourier transform,
which holds more generally for any pair of reciprocal parameters
in the right half-plane.

\begin{lemma}\label{lem:chirp}
Let $A,B\in\C$ have positive real parts and satisfy $AB=1$.
Then
\begin{equation}\label{eq:chirp}
\begin{aligned}
&\F\left[
e^{-\pi(A\|x\|^2+B\|y\|^2)}
\right](\xi,\eta)\\
&\qquad =
e^{-\pi(B\|\xi\|^2+A\|\eta\|^2)}.
\end{aligned}
\end{equation}
\end{lemma}

\begin{proof}
By the tensor-product property of the Fourier transform
and~\eqref{eq:gauss0c}, the left-hand side of~\eqref{eq:chirp}
is given by
\[
A^{-c/2}B^{-c/2}
e^{-\pi(\|\xi\|^2/A+\|\eta\|^2/B)}.
\]
Since $A$ and $B$ are reciprocal and lie in the right half-plane,
their principal logarithms satisfy $\log A+\log B=0$. Consequently,
the prefactor $A^{-c/2}B^{-c/2}$ is identically one, and the
desired identity follows upon substituting $A^{-1}=B$ and
$B^{-1}=A$.
\end{proof}

For the specific parameters in~\eqref{eq:A}, the additional
identity $B=\overline A$ implies that the Fourier transform
of the Gaussian coincides with its complex conjugate. The
construction of Theorem~\ref{thm:main} rests on preserving this
symmetry under multiplication by a suitably chosen antisymmetric
polynomial.

\section{Proof of the main theorem}\label{sec:proof}

Throughout this section, we fix an integer $c\geq1$ and take
$A$ and $B$ as in~\eqref{eq:A}. Guided by the symmetry established
in Lemma~\ref{lem:chirp}, we associate to each real polynomial
$Q$ the functions
\begin{equation}\label{eq:P}
\begin{aligned}
P(r,s)&=Q(s)-Q(r),\\
\Phi_Q(x,y)&=P(r,s)e^{-\pi(Ar+Bs)},\\
f_Q(x,y)&=\operatorname{Im}\Phi_Q(x,y).
\end{aligned}
\end{equation}
Substituting the explicit values of $A$ and $B$ gives
\begin{equation}\label{eq:f-Im}
f_Q(x,y)=
\sin\left(\frac{\pi}{2}(r-s)\right)
\bigl(Q(s)-Q(r)\bigr)
e^{-\frac{\pi\sqrt3}{2}(r+s)}.
\end{equation}
It is immediate from this expression that $f_Q$ is a real-valued
Schwartz function invariant under $O(c)\times O(c)$. Moreover,
the antisymmetry of both the sine and polynomial factors ensures
invariance under interchange of $x$ and $y$, while the sine
factor alone guarantees that
\[
f_Q(x,y)=0\qquad\text{whenever }\ell\in\Z,
\]
and hence, in particular, that $f_Q(0,0)=0$.

For any nonconstant polynomial $Q$, the resulting function is
necessarily nontrivial. Indeed, since $Q(t)-Q(0)$ has only
finitely many roots, we may choose $s\in(0,2)$ such that
$Q(s)\neq Q(0)$. Taking $x=0$ and $\|y\|^2=s$ then yields
$f_Q(0,y)\neq0$.

The construction thus satisfies all the requirements of
Theorem~\ref{thm:main} for an arbitrary nonconstant real
polynomial $Q$, with the sole exception of the Fourier
eigenvalue condition. We now show how this remaining condition
reduces to the polynomial fixed-point problem introduced in
Section~\ref{sec:opc}.

\subsection{The Fourier identity}
\label{sec:decoupling}

We first characterize the polynomials $Q$ for which multiplication
by $Q(s)-Q(r)$ preserves the Fourier symmetry of the underlying
complex Gaussian.

\begin{lemma}\label{lem:decouple}
Let $Q\in\R[t]$ and let $\Phi_Q$ be defined by~\eqref{eq:P}.
Then
\[
\widehat{\Phi_Q}=\overline{\Phi_Q},
\]
if and only if $\mathcal S_cQ-Q$ is a real constant.
In particular, the identity holds for every real polynomial
fixed by $\mathcal S_c$.
\end{lemma}

\begin{proof}
Write $\rho=\|\xi\|^2$ and $\sigma=\|\eta\|^2$.
Since $Q$ and the generalized Laguerre polynomials have real
coefficients and $B=\overline A$, the counterpart
of~\eqref{eq:opcmeaning} for the parameter $A$ follows directly
from Lemma~\ref{lem:momentsc}, giving
\[
\F_c\left[
Q(\|\cdot\|^2)e^{-\pi A\|\cdot\|^2}
\right](\xi)
=A^{-c/2}e^{-\pi B\rho}\,
\overline{(\mathcal S_cQ)(\rho)}.
\]
Together with~\eqref{eq:opcmeaning} and~\eqref{eq:gauss0c},
this allows us to compute the Fourier transform of $\Phi_Q$
separately in each variable. Recalling that the Gaussian
prefactors cancel by Lemma~\ref{lem:chirp}, we obtain
\[
\begin{aligned}
\widehat{\Phi_Q}(\xi,\eta)
={}&e^{-\pi(B\rho+A\sigma)}\\
&\times\left[
(\mathcal S_cQ)(\sigma)
-\overline{(\mathcal S_cQ)(\rho)}
\right].
\end{aligned}
\]
On the other hand, complex conjugation yields
\[
\overline{\Phi_Q}(\xi,\eta)
=\bigl(Q(\sigma)-Q(\rho)\bigr)
e^{-\pi(B\rho+A\sigma)}.
\]
Cancelling the common Gaussian factor and setting
$g=\mathcal S_cQ-Q$, we see that the desired identity is
equivalent to
\[
g(\sigma)=\overline{g(\rho)}
\qquad\text{for all }\rho,\sigma\geq0.
\]
Taking $\rho=0$ shows that $g$ is constant on $[0,\infty)$
and hence identically constant as a polynomial. Taking
$\rho=\sigma=0$ further shows that this constant is real.
Conversely, any real constant clearly satisfies the preceding
identity, completing the proof.
\end{proof}

\subsection{The cubic fixed point}
\label{sec:fixedpoint}

Lemma~\ref{lem:opc} identifies degree three as the first possible
degree of a nonconstant fixed point of $\mathcal S_c$. We now
show that this degree is attained in every dimension by the
polynomial introduced in~\eqref{eq:Qc}.

\begin{proposition}\label{prop:fixedpointc}
For every integer $c\geq1$, the polynomial
\[
Q_c(t)=t^3
-\frac{(c+4)\sqrt3}{2\pi}t^2
+\frac{(c+2)(c+4)}{4\pi^2}t,
\]
satisfies
\[
\mathcal S_cQ_c=Q_c.
\]
\end{proposition}

\begin{proof}
In view of~\eqref{eq:opc}, it suffices to evaluate the action
of $\mathcal S_c$ on the first three nonconstant monomials.
Recall that
\[
\begin{aligned}
L_1^{(\alpha)}(t)
&=\alpha+1-t,\\
L_2^{(\alpha)}(t)
&=\frac{t^2}{2}-(\alpha+2)t
+\frac{(\alpha+1)(\alpha+2)}{2},\\
L_3^{(\alpha)}(t)
&=-\frac{t^3}{6}
+\frac{\alpha+3}{2}t^2\\
&\quad
-\frac{(\alpha+2)(\alpha+3)}{2}t
+\frac{(\alpha+1)(\alpha+2)(\alpha+3)}{6}.
\end{aligned}
\]
Writing $m=c/2=\alpha+1$ and recalling that $B^{-1}=A$,
substitution into~\eqref{eq:opc} yields
\[
\begin{aligned}
(\mathcal S_cQ_c)(t)
={}&-A^6t^3
+\frac{m+2}{\pi}
\bigl(3A^5-\sqrt3 A^4\bigr)t^2\\
&+\frac{(m+1)(m+2)}{\pi^2}
\bigl(-3A^4+2\sqrt3 A^3-A^2\bigr)t\\
&+\frac{m(m+1)(m+2)}{\pi^3}
\bigl(A^3-\sqrt3 A^2+A\bigr).
\end{aligned}
\]
The algebraic relations $A^2=\sqrt3 A-1$ and $A^3=-i$
imply that
\[
\begin{aligned}
-A^6&=1,\\
3A^5-\sqrt3 A^4&=-\sqrt3,\\
-3A^4+2\sqrt3 A^3-A^2&=1,\\
A^3-\sqrt3 A^2+A&=0.
\end{aligned}
\]
Consequently,
\[
(\mathcal S_cQ_c)(t)
=t^3-\frac{(m+2)\sqrt3}{\pi}t^2
+\frac{(m+1)(m+2)}{\pi^2}t
=Q_c(t),
\]
as claimed.
\end{proof}

\subsection{Proof of Theorem~\ref{thm:main}}

Taking $Q=Q_c$ in~\eqref{eq:P}, Proposition~\ref{prop:fixedpointc}
and Lemma~\ref{lem:decouple} together yield
\[
\widehat{\Phi_{Q_c}}=\overline{\Phi_{Q_c}}.
\]
Since $\Phi_{Q_c}$ is even, Fourier inversion gives
\[
\widehat{\overline{\Phi_{Q_c}}}
=\widehat{\widehat{\Phi_{Q_c}}}
=\Phi_{Q_c}.
\]
Consequently, the imaginary part of $\Phi_{Q_c}$ is a Fourier
eigenfunction with eigenvalue $-1$. Indeed,
\[
\begin{aligned}
\widehat{f_{Q_c}}
&=\frac{1}{2i}
\left(
\widehat{\Phi_{Q_c}}
-\widehat{\overline{\Phi_{Q_c}}}
\right)\\
&=\frac{1}{2i}
\left(
\overline{\Phi_{Q_c}}-\Phi_{Q_c}
\right)
=-f_{Q_c}.
\end{aligned}
\]
As $Q_c$ is nonconstant, the observations at the beginning of
this section ensure that $f_{Q_c}$ is nonzero and possesses
all the remaining properties asserted in
Theorem~\ref{thm:main}, completing the proof.
\qed

\subsection{A general family of solutions}
\label{sec:family}

The role of the cubic polynomial $Q_c$ in the preceding proof
is entirely determined by its fixed-point property. The same
construction therefore extends to any nonconstant real polynomial
fixed by $\mathcal S_c$.

\begin{theorem}\label{thm:family}
Let $c\geq1$ be an integer and let $Q\in\R[t]$ be a nonconstant
polynomial satisfying $\mathcal S_cQ=Q$. Then the function
\begin{equation}\label{eq:fQ}
f_Q(x,y)=
\sin\left(\frac{\pi}{2}(r-s)\right)
\bigl(Q(s)-Q(r)\bigr)
e^{-\frac{\pi\sqrt3}{2}(r+s)},
\end{equation}
is a nonzero real-valued Schwartz function satisfying
\[
\widehat{f_Q}=-f_Q,
\]
invariant under the action of $O(c)\times O(c)$ and interchange
of the two factors, and vanishing identically on the integral-spin
locus $\Sigma_c$.
\end{theorem}

\begin{proof}
By Lemma~\ref{lem:decouple}, the fixed-point condition
$\mathcal S_cQ=Q$ implies that
$\widehat{\Phi_Q}=\overline{\Phi_Q}$. Taking the imaginary
part as in the proof of Theorem~\ref{thm:main} yields
$\widehat{f_Q}=-f_Q$. The remaining properties follow from
the general observations at the beginning of this section.
\end{proof}

In view of Lemma~\ref{lem:opc}, the degree of any nonconstant
polynomial fixed by $\mathcal S_c$ must be divisible by three.
The cubic $Q_c$ of Proposition~\ref{prop:fixedpointc} thus
realizes the minimal positive degree within this construction.

\subsection{Rigidity of the Gaussian parameters}
\label{sec:rigid}

A natural question arising from the preceding construction is
whether the particular Gaussian parameters in~\eqref{eq:A}
admit any freedom. We show that, within the class of functions
considered here, the Fourier conjugation identity and vanishing
on the integral-spin locus uniquely determine these parameters
up to complex conjugation.

Consider the more general ansatz
\begin{equation}\label{eq:ansatz}
f(x,y)=
\sin\bigl(\pi b(r-s)\bigr)
\bigl(Q(s)-Q(r)\bigr)
e^{-\pi a(r+s)},
\end{equation}
where $a>0$, $b\in\R$, and $Q$ is a nonconstant real polynomial.
Writing
\[
\lambda=a-ib,\qquad
\Phi_b(x,y)=
\bigl(Q(s)-Q(r)\bigr)
e^{-\pi(\lambda r+\overline\lambda s)},
\]
we recover $f=\operatorname{Im}\Phi_b$.

\begin{proposition}\label{prop:rigid}
Suppose that the function $f$ defined in~\eqref{eq:ansatz}
is not identically zero. Then the following assertions hold.
\begin{enumerate}
\item If $\widehat{\Phi_b}=\overline{\Phi_b}$, then
$a^2+b^2=1$.

\item If $f$ vanishes identically on $\Sigma_c$, then
$2b\in\Z$.

\item If both conditions hold, then
\[
(a,b)=
\left(\frac{\sqrt3}{2},\frac12\right)
\quad\text{or}\quad
\left(\frac{\sqrt3}{2},-\frac12\right).
\]
\end{enumerate}
\end{proposition}

\begin{proof}
By Lemma~\ref{lem:momentsc}, the Fourier transform of $\Phi_b$
is a nonzero polynomial multiple of
\[
e^{-\pi(\rho/\lambda+\sigma/\overline\lambda)},
\]
whereas its complex conjugate is a polynomial multiple of
\[
e^{-\pi(\overline\lambda\rho+\lambda\sigma)}.
\]
Since a nonconstant exponential cannot coincide with a rational
function on an open interval, equality of these expressions
forces the corresponding exponential parameters to agree.
In particular,
\[
\lambda^{-1}=\overline\lambda,
\]
or equivalently, $a^2+b^2=1$.

Suppose now that $f$ vanishes identically on $\Sigma_c$.
Restricting~\eqref{eq:ansatz} to the level set $r-s=2$ yields
\[
\sin(2\pi b)
\bigl(Q(s)-Q(s+2)\bigr)=0
\qquad\text{for all }s\geq0.
\]
As a nonconstant polynomial cannot be periodic, the second
factor does not vanish identically. It follows that
$\sin(2\pi b)=0$, whence $2b\in\Z$.

Combining these two conditions and writing $b=m/2$ for some
$m\in\Z$, we obtain
\[
a^2+\frac{m^2}{4}=1.
\]
The assumption $a>0$ implies $|m|<2$, while the nontriviality
of $f$ excludes $m=0$. We conclude that $m=\pm1$ and
$a=\sqrt3/2$, as claimed.
\end{proof}

Thus, up to complex conjugation, the Gaussian parameters
in~\eqref{eq:A} are uniquely determined by the two requirements
underlying our construction, independently of both the dimension
and the degree of the polynomial factor.

\section{Conformal field theories and the modular bootstrap}
\label{sec:cft}

Having established Theorem~\ref{thm:main}, we return to the
conformal field theoretic origins of the problem. Following
\cite[\S\S2.1--2.3 and 3.1--3.2]{afkhamijeddi2021}, we briefly
review the formulation of the spinning modular bootstrap in
terms of Fourier eigenfunctions. Our aim is to clarify the origin
of the conditions introduced in Section~\ref{sec:intro} and the
role of strict positivity in deriving bounds on the spectral gap.

\subsection{Conformal field theories and Narain lattices}

The spectrum of a compact, unitary two-dimensional conformal field
theory with equal left and right central charges $c$ is encoded
in its torus partition function
\begin{equation}\label{eq:Z}
Z(\tau,\bar\tau)
=\sum_{\mathrm{states}}
q^{h-c/24}\bar q^{\bar h-c/24},
\end{equation}
where $q=e^{2\pi i\tau}$, $\bar q=e^{-2\pi i\bar\tau}$, and
$h,\bar h\geq0$ denote the left and right conformal weights,
respectively. Each state is characterized by its scaling
dimension and spin,
\begin{equation}\label{eq:dimspin}
\Delta=h+\bar h,\qquad
\ell=h-\bar h.
\end{equation}
Unitarity immediately implies $\Delta\geq|\ell|$, while
invariance of the partition function under the modular
transformation $T:\tau\mapsto\tau+1$ imposes the integrality
condition $\ell\in\Z$.

Of particular interest to us are theories with
$U(1)^c\times U(1)^c$ current algebra, for which the partition
function admits the character decomposition
\begin{equation}\label{eq:Zchars}
Z(\tau,\bar\tau)
=\sum_{h,\bar h}
d_{h,\bar h}\,
\chi_h(\tau)\bar\chi_{\bar h}(\bar\tau),
\qquad
\chi_h(\tau)=\frac{q^h}{\eta(\tau)^c}.
\end{equation}
Here $\eta$ denotes the Dedekind eta function and
$d_{h,\bar h}$ the multiplicity of primary fields of conformal
weights $(h,\bar h)$. The uniqueness of the vacuum is expressed
by the condition $d_{0,0}=1$.

A geometric realization of these theories is provided by Narain
lattices. Recall that a Narain lattice $\Lambda\subset\R^{c,c}$
is an even self-dual lattice with respect to the indefinite
quadratic form
\[
(x,y)\longmapsto\|x\|^2-\|y\|^2.
\]
The associated partition function is given by
\begin{equation}\label{eq:ZNarain}
Z_\Lambda(\tau,\bar\tau)
=\frac{1}{\eta(\tau)^c\eta(-\bar\tau)^c}
\sum_{(x,y)\in\Lambda}
q^{\|x\|^2/2}\bar q^{\|y\|^2/2}.
\end{equation}
Comparing~\eqref{eq:ZNarain} with the character decomposition
in~\eqref{eq:Zchars}, we obtain a correspondence between primary
fields and lattice vectors $(x,y)\in\Lambda$, under which
\begin{equation}\label{eq:naraindim}
h=\frac{\|x\|^2}{2},
\qquad
\bar h=\frac{\|y\|^2}{2}.
\end{equation}
The scaling dimension and spin thus coincide precisely with the
quantities introduced in~\eqref{eq:rs}. In particular, the
integrality of the spin is a direct consequence of the evenness
of $\Lambda$, so that every Narain lattice is contained in the
integral-spin locus $\Sigma_c$.

Under this correspondence, the spectral gap, defined as the
smallest scaling dimension among nonvacuum primaries, acquires
a simple geometric interpretation as half the squared Euclidean
length of a shortest nonzero lattice vector,
\begin{equation}\label{eq:gap}
\Delta_1=
\min_{(x,y)\in\Lambda\setminus\{(0,0)\}}
\frac{\|x\|^2+\|y\|^2}{2}.
\end{equation}
Two examples of particular relevance to our argument are the
self-dual boson at $c=1$, for which $\Delta_1=1/2$, and the
$\mathrm{SU}(3)_1$ theory at $c=2$, for which $\Delta_1=2/3$.
While the former is known to attain the optimal bootstrap bound,
the derivation of a sharp analytic bound at $c=2$ was left open
in~\cite{afkhamijeddi2021}.

\subsection{The spinning modular bootstrap}

In addition to invariance under $T$, modular invariance requires
that the partition function be invariant under the transformation
$S:\tau\mapsto-1/\tau$, that is,
\[
Z(\tau,\bar\tau)
=Z(-1/\tau,-1/\bar\tau).
\]
Substituting the character decomposition~\eqref{eq:Zchars}
and symmetrizing with respect to the left and right conformal
weights yields the modular crossing equation
\begin{equation}\label{eq:crossing}
\sum_{h,\bar h}
d_{h,\bar h}\,
\Phi_{h,\bar h}(\tau,\bar\tau)=0,
\end{equation}
where
\begin{equation}\label{eq:PhiBoot}
\begin{aligned}
\Phi_{h,\bar h}(\tau,\bar\tau)
={}&
\chi_h(\tau)\bar\chi_{\bar h}(\bar\tau)
+\chi_{\bar h}(\tau)\bar\chi_h(\bar\tau)\\
&-\chi_h(-1/\tau)
  \bar\chi_{\bar h}(-1/\bar\tau)\\
&-\chi_{\bar h}(-1/\tau)
  \bar\chi_h(-1/\bar\tau).
\end{aligned}
\end{equation}

The central idea of the modular bootstrap is to exploit the
nonnegativity of the multiplicities $d_{h,\bar h}$ to extract
bounds on the spectrum from~\eqref{eq:crossing}. To this end,
suppose there exists a linear functional $\omega$, acting
termwise on the crossing equation, satisfying
\begin{equation}\label{eq:omega}
\begin{aligned}
\omega(\Phi_{0,0})&>0,\\
\omega(\Phi_{h,\bar h})&\geq0
\qquad\text{whenever}\qquad
h,\bar h\geq0,\\
&\hspace{1.8cm}
h-\bar h\in\Z,\quad
h+\bar h\geq\Delta_{\mathrm{gap}}.
\end{aligned}
\end{equation}
If the spectrum contained no nonvacuum primary of scaling
dimension below $\Delta_{\mathrm{gap}}$, every nonvacuum
contribution to the crossing equation would be nonnegative
after application of $\omega$. The strictly positive vacuum
contribution would then imply
\[
0=
\sum_{h,\bar h}
d_{h,\bar h}\omega(\Phi_{h,\bar h})
\geq
d_{0,0}\omega(\Phi_{0,0})>0,
\]
a contradiction. Consequently, the existence of such a
functional establishes the universal bound
\[
\Delta_1<\Delta_{\mathrm{gap}}.
\]
The force of the argument lies entirely in the strict positivity
of the vacuum contribution, which precludes the simultaneous
vanishing of all terms in the crossing equation.

\subsection{The Fourier-eigenfunction formulation}

The connection between the modular bootstrap and Fourier analysis
stems from the observation that, for the $U(1)^c$ current algebra,
the modular $S$ transformation of characters is realized by the
Euclidean Fourier transform on $\R^c$. More precisely,
\begin{equation}\label{eq:charFT}
\chi_{\|x\|^2/2}(-1/\tau)
=
\int_{\R^c}
e^{-2\pi i x\cdot\xi}
\chi_{\|\xi\|^2/2}(\tau)\dd\xi.
\end{equation}
Applying this identity to both the holomorphic and
antiholomorphic sectors leads naturally to a representation
of the bootstrap functionals in terms of Fourier-odd functions
on $\R^{2c}$, as described in~\cite[\S2.2]{afkhamijeddi2021}.

Under the identifications
\[
h=\frac{\|x\|^2}{2},
\qquad
\bar h=\frac{\|y\|^2}{2},
\]
the search for a linear functional satisfying~\eqref{eq:omega}
thus reduces to the construction of a real-valued function $f$
satisfying
\[
\widehat f=-f,\qquad
f(0,0)>0,
\]
together with the nonnegativity condition~\eqref{eq:positivity}.
In particular, the integrality of the spin translates into
the geometric constraint
\[
\ell\in\Z
\quad\Longleftrightarrow\quad
r-s\in2\Z.
\]
Following~\cite[\S3.2]{afkhamijeddi2021}, we may further impose
invariance under $O(c)\times O(c)$ and interchange of the two
factors. For our purposes, it suffices to work within the
Schwartz class, which provides the requisite regularity and
decay.

The effectiveness of this formulation is illustrated by the
numerical bounds obtained in~\cite[\S3.1]{afkhamijeddi2021}.
At truncation order $K=19$, the authors obtain
\begin{equation}\label{eq:bounds}
\begin{aligned}
c=1:\quad&
\Delta_1<\frac12+2\cdot10^{-51},\\
c=2:\quad&
\Delta_1<\frac23+2\cdot10^{-11},\\
c=4:\quad&
\Delta_1<1+10^{-4}.
\end{aligned}
\end{equation}
The proximity of these bounds to the spectral gaps of known
theories provides compelling motivation for the construction
of sharp analytic functionals.

It is in the pursuit of such sharp bounds that the relaxation
of strict positivity at the origin becomes particularly relevant.
As Theorem~\ref{thm:main} demonstrates, replacing $f(0,0)>0$
by $f(0,0)\geq0$ admits nontrivial Fourier eigenfunctions
vanishing on the entire integral-spin locus. For such functions,
the application of the corresponding functional to the crossing
equation yields the trivial identity $0=0$, irrespective of
the spectral gap.

Although the construction and Fourier identities established
in the preceding sections are entirely independent of conformal
field theory, their interpretation within the modular bootstrap
reveals an obstruction to the proposed relaxation. We now
make this obstruction precise.

\section{The nonnegativity relaxation and its failure}
\label{sec:conjecture}

\subsection{The conjecture}

Recall from Section~\ref{sec:cft} that, in the Fourier-eigenfunction
formulation of the spinning modular bootstrap, an upper bound
$\Delta_1<\Delta_{\mathrm{gap}}$ follows from the existence of a
real-valued Schwartz function $f$ satisfying
\begin{equation}\label{eq:strictcriterion}
\widehat f=-f,\qquad f(0,0)>0,
\end{equation}
together with the sign condition
\begin{equation}\label{eq:gappositivity}
f(x,y)\geq0
\qquad\text{whenever}\qquad
\ell\in\Z,\quad
\Delta\geq\Delta_{\mathrm{gap}}.
\end{equation}
As before, we may assume invariance under $O(c)\times O(c)$
and interchange of the two factors.

Motivated by the observation that an extremal functional is
expected to satisfy $f(0,0)=0$, Afkhami-Jeddi, Cohn, Hartman
and Tajdini~\cite[\S3.2]{afkhamijeddi2021} conjectured that
replacing strict positivity in~\eqref{eq:strictcriterion} by
$f(0,0)\geq0$, subject to the additional requirement
$f\not\equiv0$, would suffice to establish the nonstrict bound
$\Delta_1\leq\Delta_{\mathrm{gap}}$. This is precisely
Conjecture~\ref{conj:nonneg}, formulated in
Section~\ref{sec:problem}.

The obstruction to this relaxation lies in the distinction
between the nontriviality of $f$ on the ambient space $\R^{2c}$
and that of its restriction to the integral-spin locus $\Sigma_c$.
Theorem~\ref{thm:main} provides an explicit family of Fourier
eigenfunctions for which the former holds while the latter
fails, leading directly to a counterexample in every dimension.

\subsection{A counterexample in every dimension}

\begin{theorem}\label{thm:refute}
For every integer $c\geq1$, there exists a nonzero real-valued
Schwartz function $f$ on $\R^{2c}$ satisfying
\[
\widehat f=-f,\qquad f(0,0)=0,
\]
invariant under $O(c)\times O(c)$ and interchange of the two
factors, and satisfying~\eqref{eq:gappositivity} simultaneously
for all $\Delta_{\mathrm{gap}}>0$.

Nevertheless, for every $c\geq1$ and every
$0<\Delta_{\mathrm{gap}}<1/2$, there exists a compact unitary
CFT with $U(1)^c\times U(1)^c$ current algebra whose spectral
gap satisfies
\[
\Delta_1>\Delta_{\mathrm{gap}}.
\]
Consequently, Conjecture~\ref{conj:nonneg} fails for every
integer $c\geq1$ and every $0<\Delta_{\mathrm{gap}}<1/2$.
\end{theorem}

\begin{proof}
Let $f_c$ denote the function constructed in
Theorem~\ref{thm:main}. By construction, $f_c$ is a nonzero
Fourier-odd Schwartz function possessing the required symmetries
and vanishing identically on $\Sigma_c$. In particular,
$f_c(0,0)=0$, and the sign condition~\eqref{eq:gappositivity}
holds independently of the choice of $\Delta_{\mathrm{gap}}$.

Now consider the tensor product of $c$ self-dual compact bosons.
The resulting theory is compact and unitary, possesses
$U(1)^c\times U(1)^c$ current algebra, and has spectral gap
$\Delta_1=1/2$. Thus, for every $0<\Delta_{\mathrm{gap}}<1/2$,
the function $f_c$ satisfies all the hypotheses of
Conjecture~\ref{conj:nonneg}, whereas the spectrum of this
theory violates its conclusion.
\end{proof}

In certain dimensions, the existence of theories with larger
spectral gaps extends the range of thresholds for which the
conjecture fails. For instance, at $c=2$, the
$\mathrm{SU}(3)_1$ theory has spectral gap
$\Delta_1=2/3$~\cite[\S2.3 and Table~1]{afkhamijeddi2021}.
The very same function $f_2$ therefore provides a counterexample
for every
\[
0<\Delta_{\mathrm{gap}}<\frac23.
\]

\subsection{The role of strict positivity}

The failure of the proposed relaxation can be understood directly
from the modular crossing equation. Since $f_c$ vanishes identically
on the integral-spin locus, the associated functional $\omega_{f_c}$
annihilates every contribution to~\eqref{eq:crossing}, including
that of the vacuum. Its application therefore yields the trivial
identity
\[
0=0,
\]
irrespective of the underlying spectrum.

Strict positivity at the origin precludes precisely this
degeneracy. Indeed, if $f(0,0)>0$ and all nonvacuum primaries
have scaling dimension at least $\Delta_{\mathrm{gap}}$, the
nonnegativity of their contributions, together with the strictly
positive vacuum contribution, yields the contradiction
\[
0=
\sum_{h,\bar h}
d_{h,\bar h}\,
\omega_f(\Phi_{h,\bar h})
\geq \omega_f(\Phi_{0,0})>0.
\]

Theorem~\ref{thm:refute} thus exposes a limitation of the global
nondegeneracy condition $f\not\equiv0$. The modular crossing
equation probes the auxiliary function only through its
restriction to the integral-spin locus, on which a nontrivial
Fourier eigenfunction may vanish identically. The standard
criterion with strict positivity at the origin remains valid,
as does the possibility of recovering a weaker version of the
conjecture under additional hypotheses on the functional.

It remains an interesting question whether a natural
nondegeneracy condition on the restriction of $f$ to $\Sigma_c$
can replace strict positivity at the origin while retaining the
ability to certify sharp spectral-gap bounds.

\end{document}